\documentclass[preprint,3p, review, 10pt]{elsarticle}
\usepackage{mathrsfs}
\usepackage{amssymb}
\usepackage{amsmath}
\usepackage{caption}
\usepackage{graphicx}
\usepackage{latexsym}
\usepackage{amsthm}
\usepackage{multirow}
\usepackage{lineno}
\usepackage[colorlinks, citecolor=red]{hyperref}
\usepackage{cleveref} 
\crefname{theorem}{Theorem}{Theorems}
\crefname{lemma}{Lemma}{Lemmas}
\journal{APPLICABLE ANALYSIS}
\numberwithin{equation}{section}

\newtheorem{theorem}{Theorem}[section]
\newtheorem{lemma}{Lemma}[section]
\newtheorem{definition}{Definition}[section]

\newtheorem{remark}{Remark}[section]
\newtheorem{corollary}{Corollary}[section]
\allowdisplaybreaks
\begin{document}

\begin{frontmatter}



\title{Finite-time blow-up for a dissipative $p$-biharmonic wave equation with logarithmic nonlinearity at arbitrary positive initial energy} 


\author[1]{Guangyang Fu}
\ead{107552300585@stu.xju.edu.cn}

\author[2]{Yichun Zhao}

\author[1]{Jiang Zhou\corref{cor1}}
\ead{zhoujiang@xju.edu.cn}

\address[1]{College of Mathematics and System Sciences, Xinjiang University, Urumqi 830046, PR China}
\address[2]{School of Mathematics and Statistics, Yili Normal University, Yining 835000, PR China}

\cortext[cor1]{Corresponding author.}

\begin{abstract}
This paper investigates the initial-boundary value problem for a fourth-order strongly damped $p$-biharmonic wave equation with logarithmic nonlinearity in a bounded smooth domain. We first establish the local existence of weak solutions via the Galerkin method. By constructing an auxiliary functional and an invariant unstable set combined with a modified concavity argument, we prove finite-time blow-up of weak solutions at arbitrarily positive initial energy, and derive an explicit upper bound for the maximal existence time.
\end{abstract}


\end{frontmatter}




\section{Introduction}

In this paper, we investigate the initial-boundary value problem for a fourth-order strongly damped $p$-biharmonic wave equation with logarithmic nonlinearity:
\begin{equation}\label{1.1}
	\begin{cases}
		u_{tt}+\Delta\left(|\Delta u|^{p-2}\Delta u\right)-\Delta u_t+u_t
		=|u|^{q-2}u\ln|u|, & x\in\Omega,\ t>0, \\
		u(x,t)=\Delta u(x,t)=0, & x\in\partial\Omega,\ t>0, \\
		u(x,0)=u_0(x),\quad u_t(x,0)=u_1(x), & x\in\Omega,
	\end{cases}
\end{equation}
where $\Omega\subset\mathbb{R}^n$ ($n\ge 1$) is a bounded domain with smooth boundary, and the exponents satisfy $2 < p \le q < p\left(1+\dfrac{4}{n}\right)$. The initial data are taken as
$u_0(x)\in W_0^{2,p}(\Omega)$ and $u_1(x) \in L^2(\Omega)$.

Logarithmic nonlinearity appears in various areas of physics, including quantum mechanics and inflation cosmology \cite{2008BG,1975BBM,1976BBM,2003B}. Additionally, it arises in nuclear physics, optics, and geophysics \cite{1980CH,2003DM,2009G,2000K}. Due to these special physical meanings, research on evolution equations with logarithmic nonlinearity has attracted great attention. Readers are referred to \cite{2020DS,2019DZ,2018HH,2019LASHX,2019LWX,2024LB,2023W,2024WW,2022Y} and the references therein.

The $p$-biharmonic operator features in equations describing many physical processes: suspension bridge traveling waves, pseudoplastic fluids, lubrication and phase transitions \cite{grun2004,lazer1990,nachman1980,ortiz1999}. Yu et al. \cite{yu2025} considered the following initial-boundary value problem for a class of damped $p$-biharmonic wave equations
\[
\begin{cases}
	u_{tt}+\Delta\left(|\Delta u|^{p-2}\Delta u\right)-\Delta u_t +u_t =|u|^{q-2}u, & x\in\Omega,\ t>0,\\
	u(x,t)=\Delta u(x,t)=0, & x\in\partial\Omega,\ t>0,\\
	u(x,0)=u_0(x),\ u_t(x,0)=u_1(x), & x\in\Omega;
\end{cases}
\]
They proved the local existence of weak solutions by applying the Galerkin method. The global existence, polynomial energy decay and finite-time blow-up of weak solutions at the subcritical energy level are also proved by using the potential well method and differential inequality techniques. Finally, these results are extended in parallel to the critical case. For more work concerning $p$-biharmonic operator, see \cite{butakin2025,liang2025,zhang2023well}.

Additionally, evolution equations with such mixed strong $-\Delta u_t$ and weak $u_t$ damping terms can describe numerous phenomena in physics and other applied sciences, such as viscoelastic mechanics and quantum mechanics theory \cite{2009G,2006P}. Readers are referred to \cite{fu2026b,gazzola2006,2023W,2022Y} and the references therein.

For problem \eqref{1.1}, Zhang et al. \cite{zhang2023well} applied the Galerkin method together with potential well theory to derive subcritical-energy results, including global existence, polynomial and exponential energy decay, and finite-time blow-up with an upper bound on the blow-up time.
At the supercritical level, or equivalently for arbitrarily high initial energy, the classical potential well dichotomy ceases to apply: the sign of the Nehari functional is no longer determined solely by the energy level, so the standard separation into stable and unstable sets breaks down. For these reasons, whether solutions to \eqref{1.1} can blow up at arbitrarily positive initial energy has remained an open question.

The aim of the present paper is to fill this gap. Our main idea is to construct an appropriate auxiliary functional and to establish an invariant unstable set along the solution flow, which is well defined for arbitrarily high initial energy. More precisely, we prove that under a suitable initial condition, the Nehari functional remains negative along the solution flow, even in the supercritical energy regime. Using this invariance property and a modified concavity argument, we establish finite-time blow-up of weak solutions for initial data in this set. We also derive an explicit upper bound for the maximal existence time. As a consequence, we show that for any positive initial energy level there always exist initial data for which the corresponding solution blows up in finite time.

The remainder of this paper is organized as follows: Section 2 states the main results; Section 3 presents several key lemmas; and Section 4 provides the detailed proofs of the main results.

\section{Main results}
Throughout this paper, the following standard notations are adopted. The standard inner product on $L^2(\Omega)$ is denoted by $(\cdot,\cdot)$, i.e., $(u,w)=\int_\Omega u w\,dx$. For $1\le \gamma\le \infty$, the norm on $L^\gamma(\Omega)$ is written as $\|\cdot\|_\gamma$ with $\|u\|_\gamma := \left( \int_\Omega |u|^\gamma dx \right)^{\frac{1}{\gamma}}$. The inner product on $H_0^1(\Omega)$ is defined by $(u,w)_* := (u,w)+(\nabla u,\nabla w)$, and the associated damping norm is $\|u\|_*^2:=\|u\|_2^2+\|\nabla u\|_2^2$. For $1<p<\infty$, let $p' = \frac{p}{p-1}$ be the conjugate exponent of $p$. We take $\|u\|_{W_0^{2,p}} = \|\Delta u\|_p$ as the equivalent norm on $W_0^{2,p}(\Omega)$, denote by $W^{-2,p'}(\Omega)$ its dual space, and by $\langle \cdot,\cdot \rangle$ the dual pairing between $W^{-2,p'}(\Omega)$ and $W_0^{2,p}(\Omega)$. Let $\lambda_1>0$ stand for the first eigenvalue of $-\Delta$ under homogeneous Dirichlet boundary conditions. By the standard Poincar\'e-type inequalities, for any $u \in W_0^{2,p}(\Omega)$, we have
$
\lambda_1 \|u\|_2^2 \leq \|\nabla u\|_2^2 $ and $ \lambda_1 \|\nabla u\|_2^2 \leq \|\Delta u\|_2^2.
$

\begin{definition}[\cite{zhang2023well}]
	A function $u = u(x,t) \in L^\infty(0,T; W_0^{2,p}(\Omega))$ with $u_t \in L^2(0,T; H_0^1(\Omega))$ is said to be a weak solution to problem \eqref{1.1}, if $u(x,0) = u_0(x)$, $u_t(x,0) = u_1(x)$ a.e. in $\Omega$, and the equality
	\[
	\langle u_{tt}, w \rangle + \left(|\Delta u|^{p-2}\Delta u, \Delta w\right) + (\nabla u_t, \nabla w) + (u_t, w) = \left(|u|^{q-2}u \ln|u|, w\right)
	\]
	holds for all $w \in W_0^{2,p}(\Omega)$ and for a.e. $t \in (0,T)$.
\end{definition}

Define the energy functional, Nehari functional and potential functional respectively:
\begin{align}
	E(t) &= \frac{1}{2}\|u_t\|_2^2 + \frac{1}{p}\|\Delta u\|_p^p - \frac{1}{q}\int_\Omega |u|^q \ln|u|\,dx + \frac{1}{q^2}\|u\|_q^q, \label{2.1} \\
	I(u) &= \|\Delta u\|_p^p - \int_\Omega |u|^q \ln|u|\,dx, \label{2.2} \\
	J(u) &= \frac{1}{p}\|\Delta u\|_p^p - \frac{1}{q}\int_\Omega |u|^q \ln|u|\,dx + \frac{1}{q^2}\|u\|_q^q. \label{2.3}
\end{align}
A direct computation yields the identity:
\begin{equation}
	\label{2.4}
	J(u) = \frac{1}{q}I(u) + \frac{q-p}{pq}\|\Delta u\|_p^p + \frac{1}{q^2}\|u\|_q^q,
\end{equation}
and $E(t) = \frac{1}{2}\|u_t\|_2^2 + J(u)$.

The Nehari manifold and potential well depth are given by
\[
\mathcal{N} = \left\{ u\in W_0^{2,p}(\Omega)\setminus\{0\} : I(u)=0 \right\}, \quad d = \inf_{u\in\mathcal{N}} J(u).
\]

We denote \(\mathcal{N}^- = \{ u\in W_0^{2,p}(\Omega)\setminus\{0\} : I(u)<0 \}\) as the unstable set.

First, the local existence theorem is presented. 

\begin{theorem}
	\label{t2.1}
	Let $u_0(x) \in W_0^{2,p}(\Omega)$ and $u_1(x) \in L^2(\Omega)$, and $p, q$ satisfy $2 < p \leq q < p\left(1+\frac{4}{n}\right)$. Then there exists a $T > 0$ such that problem \eqref{1.1} admits a local solution $u(x,t)$ on $[0,T]$ satisfying
	\[
	u \in L^\infty\left(0,T;W_0^{2,p}(\Omega)\right),\ u_t \in L^2\left(0,T;H_0^1(\Omega)\right),\ u_{tt} \in L^\infty\left(0,T;W^{-2,p'}(\Omega)\right),
	\]
	where $p' = \frac{p}{p-1}$ is the conjugate exponent of $p$.
\end{theorem}

In what follows, we present the main result and a corollary.

\begin{theorem}
	\label{t2.2}
	Let $2 < p \leq q < p\left(1+\frac{4}{n}\right)$ and $u_0\in\mathcal{N}^-$. Assume that $u_0(x), u_1(x)$ satisfy
	\[
	\|u_0\|_*^2 + 2(u_0, u_1) > \frac{E(0)}{\underline{C}} > 0,
	\]
	where
	$
	\underline{C} = \frac{1}{2}\min\left\{
	\frac{q-2}{2q},\ \frac{C_* \lambda_1^2}{q^2(\lambda_1+1)}
	\right\}
	$
	and $C_*$ is defined in \cref{l3.3}.
	Then the solution $u(t)$ to problem \eqref{1.1} blows up in finite time. Moreover, the maximal existence time satisfies
	\[
	T_{\text{max}} \leq \frac{8\left[
		\left(h^2 + b_0(q-2)^2\|u_0\|_2^2\right)^{\frac{1}{2}} + h
		\right]}{b_0(q-2)^2},
	\]
	where
	$
	h = 4\|u_0\|_*^2 - (q-2)(u_0, u_1),
	$ and $
	b_0 = \frac{4q\underline{C}}{q+2}\left(
	2(u_0,u_1) + \|u_0\|_*^2 - \frac{E(0)}{\underline{C}}
	\right).
	$
\end{theorem}

\begin{corollary}
	\label{c2.1}
	Let $2 < p \leq q < p\left(1+\frac{4}{n}\right)$. For any $Q>0$, there exist initial data $(u_0,u_1)$ with $u_0\in\mathcal{N}^-$ and $u_1\in L^2(\Omega)$ such that $E(u_0,u_1)=Q$ and the corresponding solution blows up in finite time.
\end{corollary}

\section{Preliminaries}

\begin{lemma} \cite{ladyzenskaja1988,le2017}
	\label{l3.1}
	Assume that $r < \dfrac{np}{n-2p}$ for $n > 2p$, and $q \leq r < \infty$ for $n \leq 2p$, with $r \geq q \geq 1$.
	Then for any $u \in W_0^{2,p}(\Omega)$, it holds that
	\[
	\|u\|_r \leq C_{GN} \|\Delta u\|_p^\theta \|u\|_q^{1-\theta},
	\]
	where the interpolation exponent $\theta\in(0,1)$ is given by
	$
	\theta = \left( \frac{1}{q} - \frac{1}{r} \right) \left( \frac{1}{q} + \frac{2}{n} - \frac{1}{p} \right)^{-1},
	$
	and the constant $C_{GN} > 0$ depends only on $n,\,p,\,q,\,r$.
\end{lemma}

\begin{lemma} \cite{1973LE1}
	\label{l3.2}
	Let $G(t)\in C^2[0,T)$ be a positive function satisfying
	$$
	G(t)G''(t) - (1+\theta)\left(G'(t)\right)^2 \geq 0
	$$
	for some $\theta>0$. If $G(0)>0$ and $G'(0)>0$, then there exists
	$
	T^* \leq \frac{G(0)}{\theta G'(0)}
	$
	such that $\displaystyle\lim_{t\to T^{*-}} G(t) = +\infty$.
\end{lemma}

\begin{lemma} \label{l3.3}
	Assume $2 < p \leq q < p\left(1+\frac{4}{n}\right)$. If $I(u)=0$ and $u\not\equiv0$, then there exists a constant $C_*>0$ depending only on $p,q,n,\Omega$ such that
	\begin{equation}
		\label{3.1}
		\|u\|_q^q \geq C_* \|\Delta u\|_2^2,
	\end{equation}
	where the constant is explicitly given by
	\[
	C_* = |\Omega|^{\frac{2}{p}-1} \left( \frac{e\sigma}{C_{GN}^{q+\sigma}} \right)^{\frac{q}{(1-\theta)(q+\sigma)}},
	\]
	with $C_{GN}>0$ being the Gagliardo--Nirenberg interpolation constant from \cref{l3.1}, and
	\[
	\sigma = \frac{Dq(p-2)}{np(q-2)+2D},\quad
	\theta = \frac{np\sigma}{D(q+\sigma)} \quad \text{(as shown in \Cref{r3.1})},
	\]
	where $D=np+2pq-nq$.
\end{lemma}

\begin{remark} \label{r3.1}
	There exists a unique pair $(\sigma,\theta)$ with $\sigma>0$ and $\theta\in(0,1)$ satisfying both the interpolation scaling in \cref{l3.1} and the exponent matching condition \eqref{3.9}. We derive its explicit form as follows.
	
	By \cref{l3.1} with $r = q+\sigma$, the interpolation exponent is given by
	\[
	\theta = \frac{np\sigma}{D(q+\sigma)},
	\]
	where $D = np+2pq-nq > 0$ under the standing assumption $2 < p \leq q < p\bigl(1+\frac{4}{n}\bigr)$.
	
	Condition \eqref{3.9} rearranges to
	\begin{equation} \label{b3.2}
		\theta = \frac{pq - 2(q+\sigma)}{(q+\sigma)(q-2)}.
	\end{equation}
	
	Equating the two expressions for $\theta$ and canceling the positive factor $q+\sigma$, we solve for $\sigma$:
	\begin{equation} \label{b3.3}
		\sigma = \frac{Dq(p-2)}{np(q-2) + 2D}.
	\end{equation}
	Since $p>2$, $q>2$ and $D>0$, it follows immediately that $\sigma > 0$.
	
	We now verify that $(\sigma,\theta)$ fulfills the hypotheses of \cref{l3.1}. First, we show $\theta \in (0,1)$.
	From the identity $np(q-2)\sigma = D\bigl(pq - 2q - 2\sigma\bigr)$, which is equivalent to \eqref{b3.3}, we obtain
	\[
	pq - 2(q+\sigma) = \frac{np(q-2)}{D}\sigma > 0.
	\]
	Combined with \eqref{b3.2}, this implies $\theta > 0$.
	
	Next, we prove $\theta < 1$. In view of \eqref{b3.2}, and since the denominator $(q+\sigma)(q-2)$ is positive for $q>2$ and $\sigma>0$, the inequality $\theta < 1$ is equivalent to
	$
	pq - 2(q+\sigma) < (q+\sigma)(q-2).
	$
	Expanding and simplifying both sides yields $\sigma > p-q$. Since $\sigma > 0$ and $p-q \leq 0$, this inequality holds trivially. Hence $\theta \in (0,1)$.
	
	It remains to check the exponent condition for $r = q+\sigma$. For $n > 2p$, substituting \eqref{b3.3} gives
	\[
	\frac{np}{n-2p} - (q+\sigma) = \frac{2p^2 q D}{(n-2p)\bigl[np(q-2)+2D\bigr]} > 0,
	\]
	so $q+\sigma < \frac{np}{n-2p}$. For $n \leq 2p$, $q+\sigma$ is a finite exponent with $q \leq q+\sigma < \infty$, which satisfies the hypothesis of \cref{l3.1}.
\end{remark}

\begin{proof}
	By \eqref{2.2} and $I(u)=0$, we have the identity
	\begin{equation}
		\label{3.4}
		\|\Delta u\|_p^p = \int_\Omega |u|^q \ln|u|\,dx.
	\end{equation}
	
	We decompose the domain into $\Omega_1 = \{x\in\Omega : |u(x)|\leq 1\}$ and $\Omega_2 = \{x\in\Omega : |u(x)|> 1\}$. 
	On $\Omega_2$, we apply the inequality $\ln s \leq \frac{s^\sigma}{e\sigma}$ for all $s>1$, where $\sigma>0$ is to be determined.
	It follows that
	\begin{equation}
		\label{3.5}
		\begin{aligned}
			\int_\Omega |u|^q \ln|u|\,dx
			&= \int_{\Omega_1} |u|^q \ln|u|\,dx + \int_{\Omega_2} |u|^q \ln|u|\,dx \\
			&\leq \int_{\Omega_2} \frac{|u|^{q+\sigma}}{e\sigma}\,dx \\
			&\leq \frac{1}{e\sigma} \int_\Omega |u|^{q+\sigma}\,dx
			= \frac{1}{e\sigma} \|u\|_{q+\sigma}^{q+\sigma}.
		\end{aligned}
	\end{equation}
	
	By \cref{l3.1}, for any admissible exponent $r=q+\sigma$, there exists $\theta\in(0,1)$ such that
	\[
	\|u\|_{q+\sigma} \leq C_{GN} \|\Delta u\|_p^\theta \|u\|_q^{1-\theta},
	\]
	where the interpolation exponent is explicitly given by
	$
	\theta = \frac{np\sigma}{D(q+\sigma)}, D = np+2pq-nq.
	$
	Then
	\begin{equation}
		\label{3.6}
		\|u\|_{q+\sigma}^{q+\sigma} \leq C_{GN}^{q+\sigma} \|\Delta u\|_p^{\theta(q+\sigma)} \|u\|_q^{(1-\theta)(q+\sigma)}.
	\end{equation}
	
	Substituting \eqref{3.5} and \eqref{3.6} into \eqref{3.4}, we obtain
	\begin{equation}
		\label{3.7}
		\|\Delta u\|_p^p \leq \frac{C_{GN}^{q+\sigma}}{e\sigma} \|\Delta u\|_p^{\theta(q+\sigma)} \|u\|_q^{(1-\theta)(q+\sigma)}.
	\end{equation}
	
	Since $u\not\equiv 0$, we have $\|\Delta u\|_p > 0$. Dividing both sides of \eqref{3.7} by $\|\Delta u\|_p^{\theta(q+\sigma)}$ gives
	\begin{equation}
		\label{3.8}
		\|\Delta u\|_p^{p-\theta(q+\sigma)} \leq \frac{C_{GN}^{q+\sigma}}{e\sigma} \|u\|_q^{(1-\theta)(q+\sigma)}.
	\end{equation}
	
	We now fix $\sigma$ and $\theta$ by imposing the exponent matching condition
	\begin{equation}
		\label{3.9}
		\frac{p-\theta(q+\sigma)}{2} = \frac{(1-\theta)(q+\sigma)}{q},
	\end{equation}
	By \Cref{r3.1}, there exists a unique pair $(\sigma,\theta)$ with $\sigma>0$ and $\theta\in(0,1)$ satisfying both the interpolation scaling law and condition \eqref{3.9}, and $q+\sigma$ fulfills the embedding hypothesis of \cref{l3.1}.
	
	Under condition \eqref{3.9}, \eqref{3.8} simplifies to
	\begin{equation}
		\label{3.10}
		\|u\|_q^q \geq \left( \frac{e\sigma}{C_{GN}^{q+\sigma}} \right)^{\frac{q}{(1-\theta)(q+\sigma)}} \|\Delta u\|_p^2.
	\end{equation}
	
	Finally, by the H\"older inequality,
	\[
	\|\Delta u\|_2^2 \leq |\Omega|^{1-\frac{2}{p}} \|\Delta u\|_p^2
	\quad\Longleftrightarrow\quad
	\|\Delta u\|_p^2 \geq |\Omega|^{\frac{2}{p}-1} \|\Delta u\|_2^2.
	\]
	Substituting into \eqref{3.10}, we arrive at
	\[
	\|u\|_q^q \geq |\Omega|^{\frac{2}{p}-1} \left( \frac{e\sigma}{C_{GN}^{q+\sigma}} \right)^{\frac{q}{(1-\theta)(q+\sigma)}} \|\Delta u\|_2^2.
	\]
	Denoting the constant on the right-hand side by $C_*$, we obtain \eqref{3.1}.
\end{proof}

Define the auxiliary functional
\begin{equation}
	\label{3.11}
	K(t) = \|u\|_*^2 + 2(u, u_t),
\end{equation}

\begin{lemma} \label{l3.4}
	Let $u(t)$ be a weak solution to problem \eqref{1.1}. Then
	\begin{equation}
		K'(t) = 2\left(\|u_t\|_2^2 - I(u)\right).
	\end{equation}
	In particular, if $I(u(t))<0$ for all $t\in[0,t_0]$, then $K(t)$ is strictly increasing on $[0,t_0]$.
\end{lemma}

\begin{proof}
	Differentiating $K(t) = \|u\|_*^2 + 2(u,u_t)$ term by term, we get
	\[
	K'(t) = 2(u,u_t) + 2(\nabla u, \nabla u_t) + 2\|u_t\|_2^2 + 2\langle u_{tt}, u \rangle.
	\]
	Note that $(\nabla u, \nabla u_t) = \langle -\Delta u_t, u \rangle$ by integration by parts. Substituting and factoring yields
	\[
	K'(t) = 2\|u_t\|_2^2 + 2\langle u_{tt} - \Delta u_t + u_t, u \rangle.
	\]
	
	Multiplying equation \eqref{1.1} by $u$ and using the dual pairing over $\Omega$, we obtain
	\[
	\langle u_{tt} - \Delta u_t + u_t, u \rangle = -\|\Delta u\|_p^p + \int_\Omega |u|^q\ln|u|\,dx = -I(u).
	\]
	Substituting back completes the proof.
\end{proof}

Now we prove the invariance of $\mathcal{N}^-$ under high initial energy.

\begin{lemma}
	\label{l3.5}
	Assume $I(u_0)<0$ and
	\begin{equation}
		\label{eq:4.3}
		K(0) > \frac{E(0)}{\overline{C}},
	\end{equation}
	where the constant is explicitly given by
	$$
	\overline{C} = \frac{1}{2}\min\left\{
	1,\quad \frac{C_* \lambda_1^2}{q^2(1+\lambda_1)}
	\right\},
	$$
	with $C_*$ being the constant in \cref{l3.3}.
	Then $I(u(t))<0$ for all $t\in[0,T_{\text{max}})$.
\end{lemma}

\begin{proof}
	We argue by contradiction. Suppose there exists the first time $t_1>0$ such that $I(u(t_1))=0$ and $I(u(t))<0$ for $0\le t<t_1$. By \cref{l3.4}, $K(t)$ is strictly increasing on $[0,t_1]$, so
	\begin{equation}
		\label{3.14}
		K(t_1) > K(0) > \frac{E(0)}{\overline{C}}.
	\end{equation}
	
	At $t=t_1$, from \eqref{2.4} and $I(u)=0$ we have $J(u(t_1)) \ge \frac{1}{q^2}\|u\|_q^q$. Combining with \cref{l3.3}, $\|\Delta u\|_2^2 \ge \lambda_1 \|\nabla u\|_2^2$, $\|\nabla u\|_2^2 \geq \lambda_1 \|u\|_2^2$, and the Cauchy-Schwarz inequality, we obtain
	\[
	\begin{aligned}
		E(t_1)
		&= \frac12 \|u_t\|_2^2 + J(u(t_1)) \\
		&\ge \frac12 \|u_t\|_2^2 + \frac{C_*}{q^2} \|\Delta u\|_2^2 \\
		&\ge \frac12 \|u_t\|_2^2 + \frac{\lambda_1 C_*}{q^2} \|\nabla u\|_2^2 \\
		&\ge \frac12 \|u_t\|_2^2 + \frac{\lambda_1 C_*}{q^2}
		\left[\frac{1}{1+\lambda_1}\| \nabla u\|_2^2
		+\frac{\lambda_1}{1+\lambda_1} \|\nabla u\|_2^2\right] \\
		&\ge \frac12 \|u_t\|_2^2 + \frac{\lambda_1 C_*}{q^2}
		\left[\frac{\lambda_1}{1+\lambda_1}\|u\|_2^2
		+\frac{\lambda_1}{1+\lambda_1} \|\nabla u\|_2^2\right] \\
		&\ge \frac12\left[
		\|u_t\|_2^2
		+\frac{2\lambda_1^2 C_*}{q^2(1+\lambda_1)}\|u\|_2^2
		+\frac{\lambda_1^2 C_*}{q^2(1+\lambda_1)}\|\nabla u\|_2^2
		\right] \\
		&\ge \frac12 \min\left\{1,\frac{\lambda_1^2 C_*}{q^2(1+\lambda_1)}\right\}
		\big[\|u_t\|_2^2 + 2\|u\|_2^2 + \|\nabla u\|_2^2\big] \\
		&= \overline{C}\big[\|u_t\|_2^2 + 2\|u\|_2^2 + \|\nabla u\|_2^2\big] \\
		&\ge \overline{C}\big[2(u_t,u) + \|u\|_*^2\big] \\
		&= \overline{C} K(t_1).
	\end{aligned}
	\]
	
	By the energy dissipation property $E(t_1) \le E(0)$ and inequality \eqref{3.14},
	\[
	E(0) \ge E(t_1) \ge \overline{C} \cdot K(t_1) > \overline{C} \cdot \frac{E(0)}{\overline{C}} = E(0),
	\]
	which is a contradiction. Hence no such $t_1$ exists, and $I(u(t))<0$ holds for all $t\in[0,T_{\text{max}})$.
\end{proof}

\section{Proof of the Theorems}

\textbf{Proof of \cref{t2.1}}

Let $\{\omega_j\}_{j=1}^\infty$ be eigenfunctions of the biharmonic operator $\Delta^2$ under $u=\Delta u=0$ on $\partial\Omega$, normalized by $\|\omega_j\|_2=1$. They form an orthonormal basis of $L^2(\Omega)$, with finite linear combinations dense in $W_0^{2,p}(\Omega)$.
 We define the finite-dimensional subspace $U_m = \operatorname{Span}\{\omega_1, \omega_2, \cdots, \omega_m\}$. Let
\begin{equation}
	\label{4.1}
	u_0^m(x) = \sum_{j=1}^m \left( \int_\Omega u_0(x) \cdot \omega_j dx \right) \omega_j \to u_0(x) \text{ strongly in } W_0^{2,p}(\Omega)
\end{equation}
\begin{equation}
	\label{4.2}
	u_1^m(x) = \sum_{j=1}^m \left( \int_\Omega u_1(x) \cdot \omega_j dx \right) \omega_j \to u_1(x) \text{ strongly in } L^2(\Omega)
\end{equation}
as $m \to +\infty$.

Next, we construct approximate solutions $u_m(x,t)$ of problem \eqref{1.1}
\[
u_m(x,t) = \sum_{j=1}^m a_j^m(t)\omega_j(x),\quad m = 1,2,\cdots,
\]
satisfying
\begin{equation}
	\label{4.3}
	\begin{cases}
		\displaystyle \int_\Omega \left[ \ddot{u}_m + \Delta\left(|\Delta u_m|^{p-2}\Delta u_m\right) + \dot{u}_m - \Delta \dot{u}_m - |u_m|^{q-2}u_m \ln|u_m| \right] \eta dx = 0, \\[6pt]
		u_m(x,0) = u_0^m(x), \quad \dot{u}_m(x,0) = u_1^m(x),
	\end{cases}
\end{equation}
for every $\eta \in U_m$, $t \geq 0$.

Taking $\eta = \omega_j$ in \eqref{4.3}, for $j = 1,\cdots,m$, we have the following Cauchy problem for a nonlinear system of ordinary differential equations with unknown $a_j^m$:
\begin{equation}
	\label{4.4}
	\begin{cases}
		\ddot{a}_j^m(t) = F_j\left(t, a_1^m(t), a_2^m(t), \cdots, a_m^m(t)\right), \\[6pt]
		a_j^m(0) = \displaystyle \int_\Omega u_0 \cdot \omega_j dx, \quad \dot{a}_j^m(0) = \displaystyle \int_\Omega u_1 \cdot \omega_j dx,
	\end{cases}
\end{equation}
where
\[
\begin{aligned}
	F_j ={}& -\int_\Omega \left|\sum_{j=1}^m a_j^m(t)\Delta\omega_j(x)\right|^{p-2} \sum_{j=1}^m a_j^m(t)\Delta\omega_j(x) \cdot \Delta\omega_j dx - (1+\lambda_j)\dot{a}_j^m(t) \\
	&+ \int_\Omega \left( \left|\sum_{j=1}^m a_j^m(t)\omega_j(x)\right|^{q-2} \sum_{j=1}^m a_j^m(t)\omega_j(x) \ln\left|\sum_{j=1}^m a_j^m(t)\omega_j(x)\right| \right) \cdot \omega_j dx.
\end{aligned}
\]

By Peano's theorem, for all $j$, the above Cauchy problem yields a local solution $a_j^m \in L^\infty[0, T_m]$.

Now, taking $\eta = \dot{u}_m$ in \eqref{4.3}, summing over $j$ from 1 to $m$, and then integrating on $[0, t]$, we obtain
\[
\begin{aligned}
	&\int_0^t \|u_{m\tau}\|_*^2 d\tau + \frac{1}{2}\|u_{mt}\|_2^2 + \frac{1}{p}\|\Delta u_m\|_p^p - \frac{1}{q}\int_\Omega |u_m|^q \ln|u_m| dx + \frac{1}{q^2}\|u_m\|_q^q \\
	={}& \frac{1}{2}\|u_1\|_2^2 + \frac{1}{p}\|\Delta u_0\|_p^p - \frac{1}{q}\int_\Omega |u_0|^q \ln|u_0| dx + \frac{1}{q^2}\|u_0\|_q^q.
\end{aligned}
\]
Denote the right-hand side by $C_0$. Rearranging terms gives
\begin{equation}
	\label{4.5}
	\int_0^t \|u_{m\tau}\|_*^2 d\tau + \frac{1}{2}\|u_{mt}\|_2^2 + \frac{1}{p}\|\Delta u_m\|_p^p = C_0 + \frac{1}{q}\int_\Omega |u_m|^q \ln|u_m| dx - \frac{1}{q^2}\|u_m\|_q^q.
\end{equation}

We now estimate the logarithmic integral. Decompose $\Omega$ into
$\Omega_1 = \{x\in\Omega: |u_m(x)| \leq 1\}$ and $\Omega_2 = \{x\in\Omega: |u_m(x)| > 1\}.$
On $\Omega_2$, we use the inequality $\ln s \leq \frac{s^\delta}{e\delta},  \forall s>1,\ \delta>0,$
which yields
$$
\int_\Omega |u_m|^q \ln|u_m| dx \leq \int_{\Omega_2} \frac{|u_m|^{q+\delta}}{e\delta} dx \leq \frac{1}{e\delta} \|u_m\|_{q+\delta}^{q+\delta}.
$$
Since $q < p\left(1+\frac{4}{n}\right)$, we can choose $\delta>0$ sufficiently small such that $q+\delta < p\left(1+\frac{4}{n}\right)$. By \cref{l3.1},
$$
	\|u_m\|_{q+\delta} \leq C_{GN} \|\Delta u_m\|_p^\theta \|u_m\|_2^{1-\theta},
$$
where $\theta = \frac{np \cdot (q+\delta-2)}{(q+\delta) \cdot \left( np + 4p - 2n \right)}.$
Raising both sides to the power $q+\delta$, we obtain
\begin{eqnarray} \label{b4.6}
\|u_m\|_{q+\delta}^{q+\delta} \leq C_{GN}^{q+\delta} \|\Delta u_m\|_p^{\theta(q+\delta)} \|u_m\|_2^{(1-\theta)(q+\delta)}.
\end{eqnarray}
Substituting \eqref{b4.6} into \eqref{4.5} and applying Young's inequality, we arrive at
\begin{equation}
	\label{4.6}
	\begin{aligned}
		\int_0^t \|u_{m\tau}\|_*^2 d\tau + \frac{1}{2}\|u_{mt}\|_2^2 + \frac{1}{p}\|\Delta u_m\|_p^p
		&\leq C_0 + \frac{C_{GN}^{q+\delta}}{e\delta q} \|\Delta u_m\|_p^{\theta(q+\delta)} \|u_m\|_2^{(1-\theta)(q+\delta)} \\
		&\leq C_0 + \frac{C_{GN}^{q+\delta}}{e\delta q} \cdot \varepsilon \|\Delta u_m\|_p^p + \frac{C_{GN}^{q+\delta}}{e\delta q} \cdot C(\varepsilon) \|u_m\|_2^{2\beta},
	\end{aligned}
\end{equation}
where $\varepsilon \in (0,1)$, and
$\beta = \frac{p(1-\theta)(q+\delta)}{2\left(p - \theta(q+\delta)\right)} > 1$
under the subcritical condition $q+\delta < p\left(1+\frac{4}{n}\right)$. Then
\begin{equation}
	\label{4.7}
	\int_0^t \|u_{m\tau}\|_*^2 d\tau+ \frac{1}{2}\|u_{mt}\|_2^2 + \left( \frac{1}{p} - \frac{C_{GN}^{q+\delta} \varepsilon}{e\delta q} \right) \|\Delta u_m\|_p^p \leq C_0 + \frac{C_{GN}^{q+\delta} C(\varepsilon)}{e\delta q} \|u_m\|_2^{2\beta}.
\end{equation}

On the other hand, by H\"older inequality and $(a+b)^2 \leq 2(a^2+b^2)$, we have
\begin{equation}
	\label{4.8}
	\|u_m(t)\|_2^{2\beta} = \left( \int_\Omega \left(u_m(0) + \int_0^t \frac{\partial u_m(s)}{\partial t} ds\right)^2 dx \right)^\beta \leq 2^\beta \|u_m(0)\|_2^{2\beta} + 2^\beta T^{2\beta-1} \int_0^t \|u_{mt}(s)\|_2^{2\beta} ds.
\end{equation}

Combining \eqref{4.7} and \eqref{4.8}, we obtain
\[
\begin{aligned}
	&\int_0^t \|u_{m\tau}\|_*^2 d\tau + \frac{1}{2}\|u_{mt}\|_2^2 + \left( \frac{1}{p} - \frac{C_{GN}^{q+\delta} \varepsilon}{e\delta q} \right) \|\Delta u_m\|_p^p \\
	\leq{}& C_0 + \frac{C_{GN}^{q+\delta} C(\varepsilon)}{e\delta q} \left( 2^\beta \|u_m(0)\|_2^{2\beta} + 2^\beta T^{2\beta-1} \int_0^t \|u_{mt}(s)\|_2^{2\beta} ds \right),
\end{aligned}
\]
namely,
\[
\frac{1}{2}\|u_{mt}\|_2^2 \leq C_1 + C_2 \int_0^t \|u_{mt}(s)\|_2^{2\beta} ds,
\]
where $C_1 = C_0 + \frac{2^\beta C_{GN}^{q+\delta} C(\varepsilon)}{e\delta q} \|u_m(0)\|_2^{2\beta}$, $C_2 = \frac{2^\beta T^{2\beta-1} C_{GN}^{q+\delta} C(\varepsilon)}{e\delta q}$. Solving the above differential inequality, we have
$
\|u_{mt}\|_2^2 \leq C_T,
$
where $C_T$ is a positive constant dependent on $T$. Combining with \eqref{4.8}, we have
\begin{equation}
	\label{4.9}
	\|u_m(t)\|_2^{2\beta} \leq C_T;
\end{equation}
Substituting \eqref{4.9} into \eqref{4.7} and choosing $\varepsilon>0$ sufficiently small so that $\frac{1}{p} - \frac{C_{GN}^{q+\delta} \varepsilon}{e\delta q} > 0$, we obtain
$
\|\Delta u_m\|_p^p \leq C_T.
$
Combining this $W^{2,p}$ bound with \eqref{4.9} and \eqref{b4.6},
we immediately get 
\begin{eqnarray} \label{b 4.11}
	\|u_m\|_{q+\delta}^{q+\delta} \leq C_T.
\end{eqnarray}

Applying \eqref{4.7} and \eqref{4.9}, we get
\begin{equation}
	\label{4.10}
	\int_0^t \|u_{m\tau}\|_*^2 d\tau + \frac{1}{2}\|u_{mt}\|_2^2 + \left( \frac{1}{p} - \frac{C_{GN}^{q+\delta} \varepsilon}{e\delta q} \right) \|\Delta u_m\|_p^p \leq C_T.
\end{equation}

From \eqref{4.10}, it follows that
\begin{equation}
	\label{4.11}
	\begin{cases}
		\|u_m\|_{L^\infty(0,T; W_0^{2,p}(\Omega))} \leq C_T, \\
		\|u_{mt}\|_{L^2(0,T; H_0^1(\Omega))} \leq C_T, \\
		\|u_{mt}\|_{L^\infty(0,T; L^2(\Omega))} \leq C_T.
	\end{cases}
\end{equation}

It follows from \eqref{4.10} and H\"older's inequality that
\[
\begin{aligned}
	\left\| |\Delta u_m|^{p-2}\Delta u_m \right\|_{W^{-2,p'}(\Omega)}
	&= \sup_{\varphi \in W_0^{2,p}(\Omega)\setminus\{0\}} \frac{\left|\int_\Omega |\Delta u_m|^{p-2}\Delta u_m \cdot \Delta\varphi \, dx\right|}{\|\varphi\|_{W_0^{2,p}(\Omega)}} \\
	&\leq \sup_{\varphi \in W_0^{2,p}(\Omega)\setminus\{0\}} \frac{\left( \int_\Omega \left||\Delta u_m|^{p-2}\Delta u_m\right|^{\frac{p}{p-1}} dx \right)^{\frac{p-1}{p}} \left( \int_\Omega |\Delta\varphi|^p dx \right)^{\frac{1}{p}}}{\|\varphi\|_{W_0^{2,p}(\Omega)}} \\
	&= \sup_{\varphi \in W_0^{2,p}(\Omega)\setminus\{0\}} \frac{\|\Delta u_m\|_p^{p-1} \cdot \|\Delta\varphi\|_p}{\|\varphi\|_{W_0^{2,p}(\Omega)}} \\
	&\leq C \|\Delta u_m\|_p^{p-1} < C_T,
\end{aligned}
\]
which yields
\begin{equation}
	\label{4.12}
	\left\| |\Delta u_m|^{p-2}\Delta u_m \right\|_{L^\infty\left(0,T; W^{-2,p'}(\Omega)\right)} \leq C_T.
\end{equation}

It follows from \eqref{4.11} and \eqref{4.12} that
\begin{equation}
	\label{4.13}
	\begin{cases}
		u_m \rightharpoonup^* u \quad \text{weakly}^* \text{ in } L^\infty\left(0,T; W_0^{2,p}(\Omega)\right), \\
		u_{mt} \rightharpoonup u_t \quad \text{weakly in } L^2\left(0,T; H_0^1(\Omega)\right), \\
		u_{mt} \rightharpoonup^* u_t \quad \text{weakly}^* \text{ in } L^\infty\left(0,T; L^2(\Omega)\right), \\
		|\Delta u_m|^{p-2}\Delta u_m \rightharpoonup^* \chi \quad \text{weakly}^* \text{ in } L^\infty\left(0,T; W^{-2,p'}(\Omega)\right).
	\end{cases}
\end{equation}
Then, by the Browder-Minty theorem for monotone operators, we obtain
$
\chi = |\Delta u|^{p-2}\Delta u.
$
By using the first and the second estimation formulas in \eqref{4.13} and the Aubin-Lions-Simon lemma, we get
\begin{equation}
	\label{4.14}
	u_m \to u \quad \text{strongly in } C([0,T]; H_0^1(\Omega)).
\end{equation}
Therefore, $u_m(x,0)$ makes sense and
$
u_m(x,0) \to u(x,0) \text{ in } H_0^1(\Omega).
$
Also, we have
$
u_m(x,0) = u_0^m(x) \to u_0(x) \text{ in } W_0^{2,p}(\Omega).
$
Hence,
$
u(x,0) = u_0(x).
$ From \eqref{4.14}, we have
\begin{equation}
	\label{4.15}
	|u_m|^{q-2}u_m \ln|u_m| \to |u|^{q-2}u \ln|u| \quad \text{a.e. } (x,t) \in \Omega \times (0,T);
\end{equation}
Moreover, let $\alpha = \frac{q+\delta}{q+\delta-1}$. 
By H\"older's inequality, the Sobolev embedding $W_0^{2,p}(\Omega) \hookrightarrow L^{q+\delta}(\Omega)$ with constant $B_1$, 
the inequality $\ln s \leq \frac{s^\delta}{e\delta}$ for all $s>1$, the boundedness of $s^{q-1}|\ln s|$ for $0<s\leq 1$, and \eqref{4.11}, we obtain
\begin{equation}
	\label{4.16}
	\begin{aligned}
		\left\| |u_m|^{q-2}u_m \ln|u_m| \right\|_{W^{-2,p'}(\Omega)}
		&= \sup_{\varphi \in W_0^{2,p}(\Omega)\setminus\{0\}} \frac{\left| \int_\Omega |u_m|^{q-2}u_m \ln|u_m| \cdot \varphi \, dx \right|}{\|\varphi\|_{W_0^{2,p}(\Omega)}} \\
		&\leq \sup_{\varphi \in W_0^{2,p}(\Omega)\setminus\{0\}} \frac{\left( \int_\Omega \left||u_m|^{q-2}u_m \ln|u_m|\right|^\alpha dx \right)^{\frac{1}{\alpha}} \left( \int_\Omega |\varphi|^{q+\delta} dx \right)^{\frac{1}{q+\delta}}}{\|\varphi\|_{W_0^{2,p}(\Omega)}} \\
		&\leq B_1 \left( \int_\Omega \left||u_m|^{q-2}u_m \ln|u_m|\right|^\alpha dx \right)^{\frac{1}{\alpha}} \\
		&\leq B_1 \left( \int_{\Omega_1} C \, dx + \int_{\Omega_2} C |u_m|^{\alpha(q+\delta-1)} dx \right)^{\frac{1}{\alpha}} \\
		&\leq C \left( 1 + \|u_m\|_{q+\delta}^{q+\delta} \right)^{\frac{1}{\alpha}} \\
		&\leq C_T.
	\end{aligned}
\end{equation}
Combining \eqref{4.15} and \eqref{4.16}, we have
\[
|u_m|^{q-2}u_m \ln|u_m| \rightharpoonup^* |u|^{q-2}u \ln|u| \quad \text{weakly$^*$ in } L^\infty\left(0,T; W^{-2,p'}(\Omega)\right).
\]

Applying the H\"older inequality, \eqref{4.16}, and the third estimate in \eqref{4.13}, we have
\begin{equation}
	\label{4.17}
	\begin{aligned}
		\left\| u_{mtt} \right\|_{W^{-2,p'}(\Omega)}
		&= \sup_{\varphi \in W_0^{2,p}(\Omega)\setminus\{0\}} \frac{\left| \int_\Omega u_{mtt} \cdot \varphi \, dx \right|}{\|\varphi\|_{W_0^{2,p}(\Omega)}} \\
		&\leq \left\| \Delta\left(|\Delta u_m|^{p-2}\Delta u_m\right) \right\|_{W^{-2,p'}(\Omega)}
		+ \left\| \Delta u_{mt} \right\|_{W^{-2,p'}(\Omega)} \\
		&\quad + \left\| u_{mt} \right\|_{W^{-2,p'}(\Omega)}
		+ \left\| |u_m|^{q-2}u_m \ln|u_m| \right\|_{W^{-2,p'}(\Omega)} \\
		&\leq C \|\Delta u_m\|_p^{p-1} + C \|u_{mt}\|_{H_0^1(\Omega)} + C \|u_{mt}\|_2 + C_T \\
		&\leq C_T.
	\end{aligned}
\end{equation}

We can infer that
$
u_{mtt} \rightharpoonup^* u_{tt} \text{ weakly$^*$ in } L^\infty\left(0,T; W^{-2,p'}(\Omega)\right).
$
Combining $u_{tt} \in L^\infty(0,T; W^{-2,p'}(\Omega))$, $u_t \in L^2(0,T; H_0^1(\Omega))$, we have
$
u_t \in C\left(0,T; W^{-2,p'}(\Omega)\right).
$
Therefore, $u_{mt}(x,0)$ makes sense and
$
u_{mt}(x,0) \to u_t(x,0) \text{ weakly in } W^{-2,p'}(\Omega).
$
But
$
u_{mt}(x,0) = u_1^m(x) \to u_1(x) \text{ strongly in } L^2(\Omega).
$
Hence,
$
u_t(x,0) = u_1(x).
$

Now, taking $m \to \infty$ in \eqref{4.3}, it follows that
\[
\langle u_{tt}(t), \eta \rangle + \langle |\Delta u(t)|^{p-2}\Delta u(t), \Delta \eta \rangle + (u_t(t), \eta) + (\nabla u_t(t), \nabla \eta) = \left( |u|^{q-2}u \ln|u|, \eta \right),
\]
for all $\eta \in W_0^{2,p}(\Omega)$, and a.e. $t \in (0,T)$. The proof of the theorem is completed. \hfill $\square$

\textbf{Proof of \cref{t2.2}}

First, by the definition of $\overline{C}$ and $\underline{C}$, we have $\overline{C} \geq \underline{C}$. Combining this with the hypothesis gives
\[
\|u_0\|_*^2 + 2(u_0, u_1) > \frac{E(0)}{\underline{C}} \geq \frac{E(0)}{\overline{C}} > 0.
\]
Under the assumptions of \cref{l3.5}, the invariant set property holds: $I(u(t)) < 0$ for all $t \in [0, T_{\text{max}})$.

We proceed by contradiction. Suppose $u(t)$ is global. For any $T>0$, $b>0$ and $\xi>0$, define for $t \in [0, T]$
\begin{equation}
	\label{4.18}
	G(t) := \|u(t)\|_2^2 + \int_0^t \|u\|_*^2 d\tau + (T-t)\|u_0\|_*^2 + b(t+\xi)^2.
\end{equation}
Direct computations yield
\[
\begin{aligned}
	G'(t) &= 2(u, u_t) + \|u\|_*^2 - \|u_0\|_*^2 + 2b(t+\xi), \\
	G''(t) &= 2\|u_t\|_2^2 + 2\langle u_{tt}, u \rangle + 2(\nabla u, \nabla u_t) + 2(u, u_t) + 2b.
\end{aligned}
\]
Following the same procedure as in \cref{l3.4}, we arrive at
\[
G''(t) = 2\left( \|u_t\|_2^2 - I(u) + b \right).
\]

We now verify the concavity inequality
\begin{equation}
	\label{4.19}
	G(t)G''(t) - \frac{q+6}{8}\left(G'(t)\right)^2 \geq 0.
\end{equation}
Utilizing H\"older's inequality and Cauchy-Schwarz inequality, we obtain
\[
\begin{aligned}
	\left(G'(t)\right)^2
	&\leq 4\left( \|u\|_2^2 + \int_0^t \|u\|_*^2 d\tau + b(t+\xi)^2 \right)
	\left( \|u_t\|_2^2 + \int_0^t \|u_\tau\|_*^2 d\tau + b \right) \\
	&\quad + 4(T-t)\|u_0\|_*^2 \left( \|u_t\|_2^2 + \int_0^t \|u_\tau\|_*^2 d\tau + b \right).
\end{aligned}
\]
Hence
\[
\begin{aligned}
	&G(t)G''(t) - \frac{q+6}{8}\left(G'(t)\right)^2 \\
	&\geq G(t)\left[ G''(t) - \frac{q+6}{2}\left( \|u_t\|_2^2 + \int_0^t \|u_\tau\|_*^2 d\tau + b \right) \right] \\
	&= G(t)\left[ -\frac{q+2}{2}\|u_t\|_2^2 - 2I(u) - \frac{q+6}{2}\int_0^t \|u_\tau\|_*^2 d\tau - \frac{q+2}{2}b \right].
\end{aligned}
\]

Set
\[
H(t) = -\frac{q+2}{2}\|u_t\|_2^2 - 2I(u) - \frac{q+6}{2}\int_0^t \|u_\tau\|_*^2 d\tau - \frac{q+2}{2}b.
\]
Substituting the energy identity
\[
I(u) = qE(t) - \frac{q}{2}\|u_t\|_2^2 - \frac{q-p}{p}\|\Delta u\|_p^p - \frac{1}{q}\|u\|_q^q
\]
and using $E(t) = E(0) - \int_0^t \|u_\tau\|_*^2 d\tau$, we obtain
\[
H(t) = \frac{q-2}{2}\|u_t\|_2^2 - 2qE(0) + 2\left(\frac{q}{p}-1\right)\|\Delta u\|_p^p + \frac{2}{q}\|u\|_q^q + \frac{3q-6}{2}\int_0^t \|u_\tau\|_*^2 d\tau - \frac{q+2}{2}b.
\]

Applying \cref{l3.3}, $\|\Delta u\|_2^2 \geq \lambda_1 \|\nabla u\|_2^2$, $\|\nabla u\|_2^2 \geq \lambda_1 \|u\|_2^2$, and the Cauchy-Schwarz inequality, we derive:
\[
\begin{aligned}
	H(t)
	&\geq \frac{q-2}{2}\|u_t\|_2^2 + \frac{2}{q}\|u\|_q^q - 2qE(0) - \frac{q+2}{2}b \\
	&\geq \frac{q-2}{2}\|u_t\|_2^2 + \frac{2C_*}{q}\|\Delta u\|_2^2 - 2qE(0) - \frac{q+2}{2}b \\
	&\geq \frac{q-2}{2}\|u_t\|_2^2 + \frac{2\lambda_1 C_*}{q}\|\nabla u\|_2^2 - 2qE(0) - \frac{q+2}{2}b \\
	&\geq \frac{q-2}{2}\|u_t\|_2^2 + \frac{2\lambda_1 C_*}{q}\left( \frac{\lambda_1}{1+\lambda_1}\|\nabla u\|_2^2 + \frac{1}{1+\lambda_1}\|\nabla u\|_2^2 \right) - 2qE(0) - \frac{q+2}{2}b \\
	&\geq \frac{q-2}{2}\|u_t\|_2^2 + \frac{2\lambda_1 C_*}{q}\left( \frac{\lambda_1}{1+\lambda_1}\|\nabla u\|_2^2 + \frac{\lambda_1}{1+\lambda_1}\|u\|_2^2 \right) - 2qE(0) - \frac{q+2}{2}b \\
	&\geq \frac{q-2}{2}\|u_t\|_2^2 + \frac{2\lambda_1^2 C_*}{q(1+\lambda_1)}\|\nabla u\|_2^2 + \frac{2\lambda_1^2 C_*}{q(1+\lambda_1)}\|u\|_2^2 - 2qE(0) - \frac{q+2}{2}b \\
	&\geq 2q \cdot \frac{1}{2}\min\left\{ \frac{q-2}{2q},\quad \frac{C_* \lambda_1^2}{q^2(1+\lambda_1)} \right\}
	\left( \|u_t\|_2^2 + \|\nabla u\|_2^2 + 2\|u\|_2^2 \right) - 2qE(0) - \frac{q+2}{2}b \\
	&= 2q \underline{C} \left( \|u_t\|_2^2 + \|\nabla u\|_2^2 + 2\|u\|_2^2 \right) - 2qE(0) - \frac{q+2}{2}b \\
	&\geq 2q \underline{C} \left( 2(u_t,u) + \|u\|_*^2 \right) - 2qE(0) - \frac{q+2}{2}b \\
	&= 2q \underline{C} K(t) - 2qE(0) - \frac{q+2}{2}b.
\end{aligned}
\]
Since $K(t)$ is strictly increasing, it holds that
\[
K(t) > K(0) = 2(u_0, u_1) + \|u_0\|_*^2 > \frac{E(0)}{\underline{C}}.
\]
Choosing
\[
0 < b < \frac{4q\underline{C}}{q+2}\left( 2(u_0, u_1) + \|u_0\|_*^2 - \frac{E(0)}{\underline{C}} \right),
\]
we conclude $H(t) \geq 0$, and consequently inequality \eqref{4.19} holds for all $t \in [0, T]$.

Now take $\xi$ satisfying
\[
\xi > \max\left\{ 0,\quad \frac{4\|u_0\|_*^2 - (q-2)(u_0, u_1)}{(q-2)b} \right\},
\]
then $G(0) > 0$ and $G'(0) > 0$. By \cref{l3.2}, there exists $t_*>0$ such that $G(t) \to +\infty$ as $t \to t_*^-$, with
\[
t_* \leq \frac{8G(0)}{(q-2)G'(0)} = \frac{4\left( \|u_0\|_2^2 + T\|u_0\|_*^2 + b\xi^2 \right)}{(q-2)\left[ (u_0, u_1) + b\xi \right]}.
\]
For sufficiently large $T$, the right-hand side is strictly less than $T$, i.e., $t_* < T$, which contradicts the assumption that the solution exists globally on $[0,T]$. Hence the solution blows up in finite time.

To estimate $T_{\text{max}}$ from above, we define, for any $t \in (0, T_{\text{max}})$,
\[
\overline{G}(t) := \|u(t)\|_2^2 + \int_0^t \|u\|_*^2 d\tau + (T_{\text{max}}-t)\|u_0\|_*^2 + b(t+\xi)^2.
\]

Due to the foregoing arguments and the arbitrariness of $T < T_{\text{max}}$, it follows that
\[
T_{\text{max}} \leq \frac{4\left( \|u_0\|_2^2 + T_{\text{max}}\|u_0\|_*^2 + b\xi^2 \right)}{(q-2)\left[ (u_0, u_1) + b\xi \right]} = T(\xi, b),
\]
and through a direct calculation, we have
\[
T(\xi, b) \triangleq \frac{4\left( \|u_0\|_2^2 + b\xi^2 \right)}{(q-2)\left[ (u_0, u_1) + b\xi \right] - 4\|u_0\|_*^2}.
\]

Then fix a $b \in \left(0, \frac{4q\underline{C}}{q+2}\left( 2(u_0, u_1) + \|u_0\|_*^2 - \frac{E(0)}{\underline{C}} \right)\right)$. Minimizing $T(\xi, b)$ with respect to $\xi$ yields the minimum at
\[
\xi_0 = \frac{h + \sqrt{h^2 + b(q-2)^2\|u_0\|_2^2}}{b(q-2)},\quad h = 4\|u_0\|_*^2 - (q-2)(u_0, u_1),
\]
with
\[
T_{\text{min}}(\xi, b) = T(\xi_0, b) = \frac{8\left[ \sqrt{h^2 + b(q-2)^2\|u_0\|_2^2} + h \right]}{b(q-2)^2}.
\]

Minimizing $T(\xi_0, b)$ over $b$ in the admissible interval, we obtain
\[
T_{\text{max}} \leq T_{\text{min}}(\xi_0, b) = T(\xi_0, b_0) = \frac{8\left[ \left(h^2 + b_0(q-2)^2\|u_0\|_2^2\right)^{\frac12} + h \right]}{b_0(q-2)^2},
\]
where
\[
b_0 = \frac{4q\underline{C}}{q+2}\left( 2(u_0, u_1) + \|u_0\|_*^2 - \frac{E(0)}{\underline{C}} \right).
\]
The proof is complete. \hfill $\square$

\textbf{Proof of \cref{c2.1}}

Take fixed functions $\bar{u}_0 \in W_0^{2,p}(\Omega)$ and $\bar{u}_1 \in L^2(\Omega)$ satisfying
$
(\bar{u}_0, \bar{u}_1) > 0$ and $\int_\Omega |\bar{u}_0|^q \ln|\bar{u}_0| dx > 0.
$
Define $u_0 = \nu \bar{u}_0$ and $u_1 = \omega \bar{u}_1$ with parameters $\nu, \omega > 0$.

Compute the potential functional:
\[
J(\nu \bar{u}_0) = \frac{\nu^p}{p}\|\Delta \bar{u}_0\|_p^p - \frac{\nu^q}{q}\int_\Omega |\bar{u}_0|^q \ln|\bar{u}_0| dx - \frac{\nu^q \ln \nu}{q}\|\bar{u}_0\|_q^q + \frac{\nu^q}{q^2}\|\bar{u}_0\|_q^q.
\]
Since $q \geq p$, the term $-\nu^q \ln \nu$ dominates as $\nu \to +\infty$. Thus there exists $\nu_1>0$ such that
\[
J(\nu \bar{u}_0) < 0, \quad \forall\ \nu \geq \nu_1.
\]
Combined with \eqref{2.4}, we obtain
$
I(u_0) \leq q J(u_0) < 0,
$
i.e., $u_0 \in \mathcal{N}^-$.

For any given $Q>0$, take $\nu_2>0$ such that
\[
\|u_0\|_*^2 = \nu^2 \|\bar{u}_0\|_*^2 > \frac{Q}{\underline{C}}, \quad \forall\ \nu \geq \nu_2.
\]

Let $\nu = \max\{\nu_1, \nu_2\}$. Choose $\omega>0$ such that
\[
E(0) = \frac{\omega^2}{2}\|\bar{u}_1\|_2^2 + J(\nu \bar{u}_0) = Q.
\]
Since $J(\nu \bar{u}_0) < 0$, such $\omega$ always exists. Noting $(u_0, u_1) = \nu\omega (\bar{u}_0, \bar{u}_1) > 0$, we have
\[
K(0) = \|u_0\|_*^2 + 2(u_0, u_1) \geq \|u_0\|_*^2 > \frac{Q}{\underline{C}} = \frac{E(0)}{\underline{C}}.
\]
By \cref{t2.2}, the solution blows up in finite time. \hfill $\square$

\section*{Acknowledgments}
The authors would like to express their thanks to the referees for valuable advice regarding previous version of this paper. The research was supported by National Natural Science Foundation of China (12461021).

\section*{Competing interests}
The authors declare that they have no competing interests.



\begin{thebibliography}{00}

\bibitem{2008BG}
K. Bartkowski, P. G\'orka,
\newblock One-dimensional Klein-Gordon equation with logarithmic nonlinearities,
\newblock {\it J. Phys. A: Math. Theor.}, \textbf{41} (2008), 355201.
\newblock \href{https://doi.org/10.1088/1751-8113/41/35/355201}{https://doi.org/10.1088/1751-8113/41/35/355201}

\bibitem{1975BBM}
I. Bialynicki-Birula, J. Mycielski,
\newblock Wave equations with logarithmic nonlinearities,
\newblock {\it Bull. Acad. Pol. Sci. Ser. Sci. Phys. Astron.}, \textbf{3} (1975), 461--466.

\bibitem{1976BBM}
I. Bialynicki-Birula, J. Mycielski,
\newblock Nonlinear wave mechanics,
\newblock {\it Ann. Phys.}, \textbf{100} (1976), 62--93.
\newblock \href{https://doi.org/10.1016/0003-4916(76)90057-9}{https://doi.org/10.1016/0003-4916(76)90057-9}

\bibitem{2003B}
H. Buljan, A. \v{S}iber, M. Solja\v{c}i\'c, T. Schwartz, M. Segev, D.N. Christodoulides,
\newblock Incoherent white light solitons in logarithmically saturable noninstantaneous nonlinear media,
\newblock {\it Phys. Rev. E}, \textbf{68} (2003), 036607.
\newblock \href{https://doi.org/10.1103/PhysRevE.68.036607}{https://doi.org/10.1103/PhysRevE.68.036607}

\bibitem{butakin2025}
G. Butakin, E. Pi\c{s}kin,
\newblock Qualitative analysis of solutions for a parabolic $m(x)$-biharmonic equation with logarithmic nonlinearity,
\newblock {\it Filomat}, \textbf{39} (2025), no. 5, 1657--1671.
\newblock \href{https://doi.org/10.2298/FIL2505657B}{https://doi.org/10.2298/FIL2505657B}

\bibitem{1980CH}
T. Cazenave, A. Haraux,
\newblock \'Equations d'\'evolution avec non lin\'earit\'e logarithmique,
\newblock {\it Ann. Fac. Sci. Toulouse Math.}, \textbf{2} (1980), 21--51.
\newblock \href{https://doi.org/10.5802/afst.543}{https://doi.org/10.5802/afst.543}

\bibitem{2003DM}
S. De Martino, M. Falanga, C. Godano, G. Lauro,
\newblock Logarithmic Schr\"odinger-like equation as a model for magma transport,
\newblock {\it Europhys. Lett.}, \textbf{63} (2003), 472--475.
\newblock \href{https://doi.org/10.1209/epl/i2003-00547-6}{https://doi.org/10.1209/epl/i2003-00547-6}

\bibitem{2020DS}
H. Di, Y. Shang, Z. Song,
\newblock Initial boundary value problem for a class of strongly damped semilinear wave equations with logarithmic nonlinearity,
\newblock {\it Nonlinear Anal. Real World Appl.}, \textbf{51} (2020), 102968.
\newblock \href{https://doi.org/10.1016/j.nonrwa.2019.102968}{https://doi.org/10.1016/j.nonrwa.2019.102968}

\bibitem{2019DZ}
H. Ding, J. Zhou,
\newblock Global existence and blow-up for a mixed pseudo-parabolic $p$-Laplacian type equation with logarithmic nonlinearity,
\newblock {\it J. Math. Anal. Appl.}, \textbf{478} (2019), 393--420.
\newblock \href{https://doi.org/10.1016/j.jmaa.2019.05.018}{https://doi.org/10.1016/j.jmaa.2019.05.018}

\bibitem{fu2026b}
G. Fu, J. Zhou,
\newblock Global existence and blow-up for a $p$-Laplacian wave equation with logarithmic nonlinearity and singular dissipation,
\newblock {\it J. Math. Anal. Appl.}, \textbf{557} (2026), 130328.
\newblock \href{https://doi.org/10.1016/j.jmaa.2025.130328}{https://doi.org/10.1016/j.jmaa.2025.130328}

\bibitem{gazzola2006}
F. Gazzola, M. Squassina,
\newblock Global solutions and finite time blow up for damped semilinear wave equations,
\newblock {\it Ann. Inst. H. Poincar\'e C Anal. Non Lin\'eaire}, \textbf{23} (2006), 185--207.
\newblock \href{https://doi.org/10.1016/j.anihpc.2005.02.007}{https://doi.org/10.1016/j.anihpc.2005.02.007}

\bibitem{2009G}
P. G\'orka,
\newblock Logarithmic Klein--Gordon equation,
\newblock {\it Acta Phys. Pol. B}, \textbf{40} (2009), 59--66.

\bibitem{grun2004}
G. Gr\"un,
\newblock Droplet spreading under weak slippage: the waiting time phenomenon,
\newblock {\it Ann. I. H. Poincar\'e}, \textbf{21} (2004), 255--269.
\newblock \href{https://doi.org/10.1016/j.anihpc.2003.02.002}{https://doi.org/10.1016/j.anihpc.2003.02.002}

\bibitem{2018HH}
Y. He, H. Gao, H. Wang,
\newblock Blow-up and decay for a class of pseudo-parabolic $p$-Laplacian equation with logarithmic nonlinearity,
\newblock {\it Comput. Math. Appl.}, \textbf{75} (2018), 459--469.
\newblock \href{https://doi.org/10.1016/j.camwa.2017.09.027}{https://doi.org/10.1016/j.camwa.2017.09.027}

\bibitem{2000K}
W. Kr\'olikowski, D. Edmundson, O. Bang,
\newblock Unified model for partially coherent solitons in logarithmically nonlinear media,
\newblock {\it Phys. Rev. E}, \textbf{61} (2000), 3122.
\newblock \href{https://doi.org/10.1103/PhysRevE.61.3122}{https://doi.org/10.1103/PhysRevE.61.3122}

\bibitem{ladyzenskaja1988}
O. A. Ladyzenskaja,
\newblock {\it Linear and quasi-linear equations of parabolic type},
\newblock American Mathematical Society, Providence, 1988.

\bibitem{lazer1990}
A. C. Lazer, P. J. McKenna,
\newblock Large-amplitude periodic oscillations in suspension bridges: some new connections with nonlinear analysis,
\newblock {\it SIAM Rev.}, \textbf{32} (1990), no. 4, 537--578.
\newblock \href{https://doi.org/10.1137/1032004}{https://doi.org/10.1137/1032004}

\bibitem{le2017}
C. N. Le, X. T. Le,
\newblock Global solution and blow-up for a class of $p$-Laplacian evolution equations with logarithmic nonlinearity,
\newblock {\it Acta Appl. Math.}, \textbf{151} (2017), no. 1, 149--169.
\newblock \href{https://doi.org/10.1007/s10440-017-0106-5}{https://doi.org/10.1007/s10440-017-0106-5}

\bibitem{1973LE1}
H. A. Levine,
\newblock Some nonexistence and instability theorems for solutions of formally parabolic equation of the form $Pu_t = -Au + \mathcal{F}(u)$,
\newblock {\it Arch. Ration. Mech. Anal.}, \textbf{51} (1973), 371--386.
\newblock \href{https://doi.org/10.1007/BF00263041}{https://doi.org/10.1007/BF00263041}

\bibitem{2019LASHX}
W. Lian, M. S. Ahmed, R. Xu,
\newblock Global existence and blow-up of solution for semilinear hyperbolic equation with logarithmic nonlinearity,
\newblock {\it Nonlinear Anal.}, \textbf{184} (2019), 239--257.
\newblock \href{https://doi.org/10.1016/j.na.2019.02.015}{https://doi.org/10.1016/j.na.2019.02.015}

\bibitem{2019LWX}
W. Lian, R. Xu,
\newblock Global well-posedness of nonlinear wave equation with weak and strong damping terms and logarithmic source term,
\newblock {\it Adv. Nonlinear Anal.}, \textbf{9} (2019), 613--632.
\newblock \href{https://doi.org/10.1515/anona-2020-0016}{https://doi.org/10.1515/anona-2020-0016}

\bibitem{liang2025}
B. Liang, S. Liu, Y. Ma,
\newblock On a $p$-Laplacian equation with a second-order $q$-Laplacian diffusion of fourth-order,
\newblock {\it Nonlinear Differ. Equ. Appl.}, \textbf{32} (2025), 39.
\newblock \href{https://doi.org/10.1007/s00030-025-01041-x}{https://doi.org/10.1007/s00030-025-01041-x}

\bibitem{2024LB}
B. Liu, M. Liu,
\newblock Critical blow-up exponent for a doubly dispersive quasilinear wave equation,
\newblock {\it Z. Angew. Math. Phys.}, \textbf{75} (2024), 151.
\newblock \href{https://doi.org/10.1007/s00033-024-02296-7}{https://doi.org/10.1007/s00033-024-02296-7}

\bibitem{nachman1980}
A. Nachman, A. Callegari,
\newblock A nonlinear singular boundary value problem in the theory of pseudoplastic fluids,
\newblock {\it SIAM J. Appl. Math.}, \textbf{38} (1980), no. 2, 275--281.
\newblock \href{https://doi.org/10.1137/0138024}{https://doi.org/10.1137/0138024}

\bibitem{ortiz1999}
M. Ortiz, E. Repetto, A. H. Si,
\newblock A continuum model of kinetic roughening and coarsening in thin films,
\newblock {\it J. Mech. Phys. Solids}, \textbf{47} (1999), 697--730.
\newblock \href{https://doi.org/10.1016/S0022-5096(98)00102-1}{https://doi.org/10.1016/S0022-5096(98)00102-1}

\bibitem{2006P}
V. Pata, S. Zelik,
\newblock Smooth attractors for strongly damped wave equations,
\newblock {\it Nonlinearity}, \textbf{19} (2006), 1495--1506.
\newblock \href{https://doi.org/10.1088/0951-7715/19/7/001}{https://doi.org/10.1088/0951-7715/19/7/001}

\bibitem{2023W}
X. Wu, X. Yang, L. Cheng,
\newblock Global well-posedness of wave equation with weak and strong damping terms, $p$-Laplacian and logarithmic nonlinearity source term,
\newblock {\it Nonlinear Anal. Real World Appl.}, \textbf{74} (2023), 103958.
\newblock \href{https://doi.org/10.1016/j.nonrwa.2023.103958}{https://doi.org/10.1016/j.nonrwa.2023.103958}

\bibitem{2024WW}
X. Wu, X. Yang, Y. Gao,
\newblock Blow-up and decay for a class of pseudo-parabolic equation with $p$-Laplacian operator and nonlinearity source,
\newblock {\it J. Math. Anal. Appl.}, \textbf{538} (2024), 128408.
\newblock \href{https://doi.org/10.1016/j.jmaa.2024.128408}{https://doi.org/10.1016/j.jmaa.2024.128408}

\bibitem{2022Y}
H. Yang, Y. Han,
\newblock Blow-up for a damped $p$-Laplacian type wave equation with logarithmic nonlinearity,
\newblock {\it J. Differ. Equ.}, \textbf{306} (2022), 569--589.
\newblock \href{https://doi.org/10.1016/j.jde.2021.10.036}{https://doi.org/10.1016/j.jde.2021.10.036}

\bibitem{yu2025}
F. Yu, X. Wu, Y. Zhao,
\newblock Global existence and blow-up of solutions for a class of $p$-biharmonic wave equations with damping terms and power sources,
\newblock {\it Math. Methods Appl. Sci.}, \textbf{48} (2025), 218--236.
\newblock \href{https://doi.org/10.1002/mma.10324}{https://doi.org/10.1002/mma.10324}

\bibitem{zhang2023well}
M. Zhang, Z. Liu, X. Zhang,
\newblock Well-posedness and asymptotic behavior for the dissipative $p$-biharmonic wave equation with logarithmic nonlinearity and damping terms,
\newblock {\it Comput. Math. Math. Phys.}, \textbf{63} (2023), 1103--1121.
\newblock \href{https://doi.org/10.1134/S0965542523060192}{https://doi.org/10.1134/S0965542523060192}


\end{thebibliography}
\end{document}